\documentclass[11pt]{article}
\usepackage{graphicx}
\usepackage[utf8]{inputenc}
\usepackage{xcolor}
\usepackage{mathrsfs}
\usepackage{amsmath,amsthm,amssymb,amscd}
\usepackage{booktabs} 
\usepackage{float}
\usepackage[hyperfootnotes=false, colorlinks, linkcolor={blue}, citecolor={magenta}, filecolor={blue}, urlcolor={blue}, plainpages=false, pdfpagelabels]{hyperref}
\usepackage[overload]{textcase} 
\usepackage{mathtools}
\usepackage[numbers,sort&compress]{natbib} 
\usepackage{etoolbox} 
\apptocmd{\sloppy}{\hbadness 10000\relax}{}{} 
\usepackage[left=2.5cm, right=2.5cm, top=3cm]{geometry}
\allowdisplaybreaks
\usepackage{enumerate}
\allowdisplaybreaks[1]
\usepackage[shortlabels]{enumitem}
\usepackage{bm}
\usepackage{url}
\usepackage[multiple]{footmisc}

\usepackage{colonequals}
\usepackage{longtable} 
\usepackage[ampersand]{easylist}
\usepackage{ltablex,booktabs}
\usepackage[
         ordering=Kac,
         edge/.style=black,
         indefinite-edge={draw=green,fill=white,densely dashed},
         indefinite-edge-ratio=2,
         mark=o,
         root-radius=0.1cm]
         {dynkin-diagrams}
\usepackage{stmaryrd}
\usepackage{tikz-cd} 
\usepackage{ytableau}
\usepackage{makecell}
\usepackage{nicematrix}

\newcommand{\Ind}{{\rm Ind}}

\newcommand{\forget}[1]{}
\def\qdots{\mathinner{\mkern1mu\raise0pt\vbox{\kern7pt\hbox{.}}\mkern2mu
\raise3.4pt\hbox{.}\mkern2mu\raise7pt\hbox{.}\mkern1mu}}

\usepackage{pifont}

\usepackage[makeroom]{cancel}

\newtheorem{lemma}{Lemma}[section]
\newtheorem{theorem}[lemma]{Theorem}

\newtheorem{proposition}[lemma]{Proposition}

\newtheorem{remark}[lemma]{Remark}

\newcommand\blfootnote[1]{%
	\begingroup
	\renewcommand\thefootnote{}\footnote{#1}%
	\addtocounter{footnote}{-1}%
	\endgroup
}
\usepackage[toc,page, title, titletoc]{appendix}
\makeatother
\makeatletter
\newcommand\appendix@section[1]{%
	\refstepcounter{section}%
	\orig@section*{Appendix \@Alph\c@section: #1}%
	\addcontentsline{toc}{section}{Appendix \@Alph\c@section: #1}%
}
\g@addto@macro\appendix{\let\section\appendix@section}
\let\orig@section\section
\makeatother
\makeatletter
\def\thickhline{%
  \noalign{\ifnum0=`}\fi\hrule \@height \thickarrayrulewidth \futurelet
   \reserved@a\@xthickhline}
\def\@xthickhline{\ifx\reserved@a\thickhline
               \vskip\doublerulesep
               \vskip-\thickarrayrulewidth
             \fi
      \ifnum0=`{\fi}}
\makeatother

\title{Multivariable Rankin-Selberg Integrals on $\mathrm{GL}_{2m+1}$}
\author{Ning Ma}
\date{}

\begin{document}
\maketitle

\blfootnote{2020 Mathematics Subject Classification: 11F66, 11F70, 22E45. \\ \hspace*{0.2in } Key words and phrases: Rankin-Selberg integral,  Whittaker model, $L$-functions.}

\begin{abstract}
We study two three-variable Rankin–Selberg integrals for cuspidal automorphic representations of \(\mathrm{GL}_{2m+1}\) with trivial central character. Under the stated convergence assumptions, both integrals unfold to the Whittaker model. At each unramified place, the normalized local integral is a product of three \(L\)-factors at independent arguments. Both integrals belong to the odd-rank family identified by D. Ginzburg \cite{G2006}.
\end{abstract}

\section{Introduction}

In the paper \cite{G2006}, D. Ginzburg’s classification of Eulerian integrals on \(\mathrm{GL}_n\) includes an odd-rank family associated with the unipotent orbits \((2^m,1)\) and \((3,2^{m-1})\). His later paper \cite{Gin2014} states that the odd-rank integrals unfold to a Whittaker coefficient. In even rank, Pollack and Shah \cite{Pollack2017} constructed a three-variable integral on \(\mathrm{GL}_4\), and Loh \cite{loh2026} proved Ginzburg's Conjecture~3 of \cite{G2006}, by considering a cusp form on \(\mathrm{GL}_{2r}\) integrated against a generalized Speh representation and an Eisenstein series attached to $P_{r,r-1,1}$. He also treats the unramified factors of the integral in which the Speh representation is replaced by the Eisenstein series $E_{P_{r,r}}$.

We study two realizations of the odd-rank family, which give two Rankin–Selberg integrals in three complex variables. For $m=1$, our second integral is the classical $\mathrm{GL_3}\times \mathrm{GL_3}$ Rankin--Selberg integral that was studied by Jacquet and Shalika in \cite{J-S1981I} with the Borel Eisenstein series $E_{P_{1,1,1}}$ in place of the second cusp form. Unlike the even-rank family, the unipotent orbit \((2^m,1)\) is attached to two standard parabolic subgroups , $P_{m,m+1}$ and $P_{m+1,m}$. For a cusp form in a cuspidal automorphic representation \(\pi\) of \(\mathrm{GL}_{2m+1}\) with trivial central character, we integrate the cusp form against two degenerate Eisenstein series attached to the pairs of standard parabolic subgroups
\[
(P_{m,m+1},P_{m,1,m})
\qquad\text{and}\qquad
(P_{m+1,m},P_{m,m,1}).
\]
Under the stated absolute convergence assumptions, cuspidality eliminates the non-open double cosets. We then unfold the remaining integral to the Whittaker model by applying the Shalika–Piatetski-Shapiro Fourier expansion to $\varphi(g)$. 

At the unramified local places, the local integral for each pair is a product of three local \(L\)-factors with independent arguments. Both pairs give the standard and exterior-square factors of \(\pi_v\). The first pair gives a third factor equal to the standard factor of \(\widetilde{\pi}_v\), while the second gives a second standard factor of \(\pi_v\).

\section{Notations}

Let $F$ be a number field and let $\mathbb{A}$ be its ring of adeles. In this paper, for any linear algebraic group $G$, we set $[G]=G(F)\backslash G(\mathbb{A})$. Let 
$$e_i=(0,\cdots,0,\underset{i}{1},0,\cdots,0),\text{ }i=1,2,\cdots,2m+1$$
be the standard basis vectors of a vector space of dimension $2m+1$. We denote by
$$M(e_{i_1},e_{i_2},\cdots,e_{i_{2m+1}})$$
the matrix whose rows are row vectors $e_{i_1},e_{i_2},\cdots,e_{i_{2m+1}}$.

Let $\varphi$ be a cusp form of $GL_{2m+1}(\mathbb{A})$ with trivial central character. Let $\psi$ be an nontrivial additive character of $F\backslash\mathbb{A}$, $B$ be the standard Borel subgroup of $GL_{2m+1}$, and we have $B=TN$ where $T$ is the standard maximal torus and $N$ the unipotent radical of $B$. We define 
$$\psi_N:[N]\rightarrow\mathbb{C}^{\times}$$ 
to be a character given by
$$\psi_N(u)=\psi(\sum_{i=1}^{2m}u_{i,i+1}), \text{ for }u=(u_{i,j})\in N(\mathbb{A}).$$
Then we write the associated Whittaker coefficient $W_{\varphi}(g)$ as
$$W_{\varphi}(g)=\int_{[N]}\varphi(ug)\psi_N^{-1}(u)du.$$

Next, we will define the Eisenstein series associated to the above parabolic subgroups. Let $w, s_1, s_2\in \mathbb{C}$. For the group $P=P_{m,m+1}$, let 
$$\Ind_{P(\mathbb{A})}^{GL_{2m+1}(\mathbb{A})}\delta_{P}^w$$ 
denote the space of all smooth functions $f_w(g)$ on $GL_{2m+1}(\mathbb{A})$ satisfying 
$$f_w(hg)=\delta_P^w(h)f_w(g)$$ 
for all $h\in P(\mathbb{A})$ and $g\in GL_{2m+1}(\mathbb{A})$. The associated Eisenstein series is defined by the following
$$E_P(g,f_w)=\sum_{\gamma\in P(F)\backslash GL_{2m+1}(F)}f_w(\gamma g).$$
For the group $Q=P_{m,1,m}$, let 
$$\Ind_{Q(\mathbb{A})}^{GL_{2m+1}(\mathbb{A})}\delta_{P_{m,m+1}}^{s_1}\delta_{P_{m+1,m}}^{s_2}$$ 
denote the space of all smooth functions $f_{s_1,s_2}(g)$ on $GL_{2m+1}(\mathbb{A})$ satisfying 
$$f_{s_1,s_2}(hg)=\delta_{P_{m,m+1}}^{s_1}(h)\delta_{P_{m+1,m}}^{s_2}(h)f_{s_1,s_2}(g)$$ for all $h\in Q(\mathbb{A})$ and $g\in GL_{2m+1}(\mathbb{A})$. The associated Eisenstein series is defined by the following
$$E_Q(g,f_{s_1,s_2})=\sum_{\gamma\in Q(F)\backslash GL_{2m+1}(F)}f_{s_1,s_2}(\gamma g).$$
And similarly, we can define the Eisenstein series for the pair $(P_{m+1,m},P_{m,m,1})$. For a given cusp form $\varphi$ and the two pairs above $(P,Q)$, we define the global integral
\begin{align}
   I(\varphi,w, s_1, s_2)=\int_{GL_{2m+1}(F)Z(\mathbb{A})\backslash GL_{2m+1}(\mathbb{A})}\varphi(g)E_P(g,f_w)E_{Q}(g,f_{s_1,s_2})dg.\label{global int} 
\end{align}
In this paper, we shall compute the integral for the pair $(P_{m,m+1},P_{m,1,m})$ in details, the computation of the integral of the second pair $(P_{m+1,m},P_{m,m,1})$ is basically the same and we only state the main theorems for this pair.

Finally, in order to complete the unfolding we need the following
\begin{lemma}\label{lemma2.1}
The quotient space $P_{m,m+1}(F)\backslash GL_{2m+1}(F)/P_{m,1,m}(F)$ is a finite set, consisting of $2m+1$ double cosets. One can choose the representatives as follows, let \(t_1<\cdots<t_m, u_{m+1}<\cdots<u_{2m+1}\) be an arrangement of \(1,2,\cdots,2m+1\). Then the set of permutation matrices with \(1\)'s at
\[
(i,t_i)\quad (1\le i\le m),
\qquad
(m+j,u_{m+j})\quad (1\le j\le m+1)
\]
gives a complete set of representatives of the double coset space.
\end{lemma}

\begin{proof} 
Let $S_n$ be the symmetric group on $n$ letters. Then the Bruhat decomposition gives a bijection of sets
\[
(S_m\times S_{m+1})\backslash S_{2m+1}/(S_m\times S_1\times S_m)
\;\xrightarrow{\;\sim\;}\;
P_{m,m+1}(F)\backslash \mathrm{GL}_{2m+1}(F)/P_{m,1,m}(F),
\]
here a permutation in the left hand side is mapped to its permutation matrix in the right hand side. Next, we identify each element in $S_{2m+1}$ with a $(2m+1)\times(2m+1)$ permutation matrix and divide it into the following blocks
$$\begin{pNiceArray}{ccc|c|ccc}[first-row,first-col]
  &   & m &   & 1 &  & m & \\
  &   &   &   &   &  &   & \\
m &   &   &   &   &  &   &  \\
  &   &   &   &   &  &   &   \\
\hline
    &  &  &   &   &  &   & \\
m+1 &  &  &   &   &  &   &   \\
    &  &  &   &   &  &   &
\end{pNiceArray}.$$
Then the left action of $S_m\times S_{m+1}$ can be viewed as permuting rows within each row block, and the right action of $S_m\times S_1\times S_m$ is permuting columns within each column block. So the representatives follow. On the other hand, to count the number of double cosets, one only needs to consider two cases. If 1 is in the upper part of the middle column, then the number of 1's in the upper-left $m\times m$ block has $m$ choices. If 1 is in the lower part of the middle column, then the number of 1's in the upper-left $m\times m$ block has $m+1$ choices. So the total number is $2m+1$. 

\end{proof}

For the computation, we shall denote the open big cell by 
$$\gamma_0^{-1}=\begin{pmatrix}
    0 & 0 & I_m\\
    I_m & 0 & 0\\
    0& 1& 0
\end{pmatrix}.
$$
And then for $\gamma_0$ we have the following decomposition $\gamma_0=\gamma_2\gamma_1$, where
$$\gamma_1^{-1}=M(e_2,e_4,\cdots,e_{2m}, e_1, e_3,\cdots, e_{2m+1})$$
and 
$$\gamma_2=M(e_1,e_3,\cdots,e_{2m-1}, e_{2m+1}, e_2,\cdots, e_{2m}).$$
Finally, for the pair $(P_{m+1,m},P_{m,m,1})$ we have
{\renewcommand{\thelemma}{2.1 B}
\begin{lemma}\label{lemma2.1B}
The quotient space $P_{m,m,1}(F)\backslash GL_{2m+1}(F)/P_{m+1,m}(F)$ is a finite set and it has $2m+1$ double cosets. Let \(t_1<\cdots<t_m\) and \(u_1<\cdots<u_{m+1}\) be a permutation of $1,2,\cdots,2m+1$. The complete set of representatives is given by the permutation matrices with \(1\)'s at
\[
(t_i,m+1+i)\quad (1\le i\le m),
\qquad
(u_j,j)\quad (1\le j\le m+1).
\]
\end{lemma}}
\begin{proof}
    The argument of Lemma \ref{lemma2.1} applies.

\end{proof}

\section{The Unfolding}

In this section we will show that the global integrals (\ref{global int}) are Eulerian. The explicit computation is given for the pair $(P_{m,m+1},P_{m,1,m})$ and we also write the corresponding theorem for the pair $(P_{m+1,m}, P_{m,m,1})$. In fact, we have

\begin{theorem}\label{main theorem}
    For $Re(w)$, $Re(s_1)$, $Re(s_2)$, $Re(s_1-s_2+w)$ and $Re((m+1)s_1+ms_2-mw)$ are all sufficiently large, the integral ~\eqref{global int} of the pair $(P_{m,m+1},P_{m,1,m})$ is convergent and it unfolds to
    $$I(\varphi,w, s_1, s_2)=\int_{N_1(\mathbb{A})Z(\mathbb{A})\backslash GL_{2m+1}(\mathbb{A})}W_{\varphi}(g)f_w(\gamma_1^{-1}g)f_{s_1,s_2}(\gamma_2g)dg,$$
    where $N_1$ is a unipotent subgroup with entry $n_{i,j}=0$ unless $i\equiv j(\text{mod.}2)$. 
\end{theorem}

\begin{proof} 
Let $G=GL_{2m+1}$ and $(P,Q)=(P_{m,m+1},P_{m,1,m})$, we first unfold the Eisenstein series $E_P(g,f_w)$ and then the Eisenstein series $E_Q(g,f_{s_1,s_2})$, we have
\begin{align*}
    I(\varphi,w, s_1, s_2)&=\int\limits_{P(F)Z(\mathbb{A})\backslash G(\mathbb{A})}\varphi(g)f_{w}(g)E_Q(g,f_{s_1,s_2})dg\\
    &=\int\limits_{P(F)Z(\mathbb{A})\backslash G(\mathbb{A})}\varphi(g)f_{w}(g)\sum_{\gamma\in Q(F)\backslash G(F)}f_{s_1,s_2}(\gamma g)dg\\
    &=\int\limits_{P(F)Z(\mathbb{A})\backslash G(\mathbb{A})}\varphi(g)f_{w}(g)\sum_{\tau_1\in Q\backslash G/P}\sum_{\tau_2\in Q\backslash Q\tau_1 P}f_{s_1,s_2}(\tau_1\tau_2 g)dg\\
    &=\sum_{\tau_1\in Q\backslash G/P}\int\limits_{P(F)Z(\mathbb{A})\backslash G(\mathbb{A})}\varphi(g)f_{w}(g)\sum_{\tau_2\in \tau_1^{-1}Q\tau_1\cap P\backslash P}f_{s_1,s_2}(\tau_1\tau_2 g)dg\\
    &=\sum_{\tau_1\in Q\backslash G/P}\int\limits_{\tau_1^{-1}Q\tau_1\cap P(F)Z(\mathbb{A})\backslash G(\mathbb{A})}\varphi(g)f_{w}(g)f_{s_1,s_2}(\tau_1g)dg.
\end{align*}

Next, we shall show the only non-vanishing term is given by the open orbit $\gamma_0$. Let $$\gamma\in Q(F)\backslash G(F)/P(F)$$ 
and suppose $\gamma\neq\gamma_0$. Then by Lemma \ref{lemma2.1} we have 
$$\gamma^{-1}=M(e_{t_1},e_{t_2},\cdots,e_{t_m},e_{u_{m+1}},e_{u_{m+2}},\cdots,e_{u_{2m+1}})$$
for some given numbers \(t_1<\cdots<t_m, u_{m+1}<\cdots<u_{2m+1}\) and in the upper-left $m\times(m+1)$ block of $\gamma^{-1}$, there are $r\text{ }(\ge 1)$ 1's. Now consider the matrix
$$u=\begin{pmatrix}
    I_{2m+1-r} & B\\
    O      & I_r
\end{pmatrix}\in N_{2m+1-r,r}.$$
By a simple matrix computation we have $u\in P_{m,m+1}$ and $\gamma u\gamma^{-1}\in P_{m,1,m}$, and therefore the unipotent radical $N_{2m+1-r,r}\subset \gamma^{-1}Q\gamma\cap P$. So the term corresponding to $\gamma$ will collapse to an inner integral
$$\int_{[N_{2m+1-r,r}]}\varphi(ng)dn=0$$
by the cuspidality of $\varphi$.

Finally, we are left with the big open cell integral

\begin{align*}
    I(\varphi,w, s_1, s_2)&=\int\limits_{(\gamma_0^{-1}Q\gamma_0\cap P)(F)Z(\mathbb{A})\backslash G(\mathbb{A})}\varphi(g)f_{w}(g)f_{s_1,s_2}(\gamma_0g)dg\\
    &=\int\limits_{(\gamma_2^{-1}Q\gamma_2\cap \gamma_1P\gamma_1^{-1})(F)Z(\mathbb{A})\backslash G(\mathbb{A})}\varphi(g)f_{w}(\gamma_1^{-1}g)f_{s_1,s_2}(\gamma_2g)dg,
\end{align*} where we use the decomposition $\gamma_0=\gamma_2\gamma_1$. Also notice that 
$$(\gamma_2^{-1}Q\gamma_2\cap \gamma_1P\gamma_1^{-1})(F)=P^0_{2m,1}(F)Z(F),$$
here $P^0_{2m,1}$ is the subgroup of parabolic subgroup $P_{2m,1}$ with entry $n_{i,j}=0$ unless $i\equiv j(\text{mod.}2)$.
We write $P^0_{2m,1}=M_{2m}^0U_{2m+1}^0$, where $M_{2m}^0$ is a subgroup of the Levi of $P_{2m,1}$ and $U_{2m+1}^0$ is a unipotent subgroup of the form
$$u_{2m}=\begin{pmatrix}
    I_{2m} & v_{2m}\\
    0     & 1
\end{pmatrix},\text{ where the column }v_{2m}\text{ is supported on the odd rows}.
$$
Recall that we have the Shalika–Piatetski-Shapiro expansion of a cusp form $\varphi$:
$$\varphi(g)=\sum_{\gamma\in N_{2m}(F)\backslash GL_{2m}(F)}W_{\varphi}(\begin{pmatrix}
    \gamma & \\
           & 1
\end{pmatrix}g), \text{ where }g\in G(\mathbb{A}).$$
Plugging the above into the integral and also notice that $\gamma_1^{-1}u_{2m}\gamma_1\in P_{m,m+1}$ and $\gamma_2u_{2m}\gamma_2^{-1}\in P_{m,1,m}.$ Thus we can separate the integral over $[U^0_{2m+1}]$, 
\begin{align*}
    \int_{[U_{2m+1}^0]}\psi(\sum_{i=0}^{m-1}\gamma_{2m,2i+1}x_{2i+1})du_{2m}=\begin{cases}
        1, & \mbox{if }\gamma_{2m,2i+1}=0, i=0,1,2,\cdots,m-1;\\
        0, & \mbox{otherwise.}
    \end{cases}
\end{align*}
This means that the non-vanishing terms are those $\gamma$ whose last row is supported on the even columns. Now, we can write $\gamma$ as
$$
\begin{pmatrix}
    \gamma_1 & 0\\
    0     & 1
\end{pmatrix}\begin{pmatrix}
      &   & I_{2m}  &   &       & 0 &0 \\
    0 & * & 0 & * & \cdots      &0 & 1
\end{pmatrix},
$$
and the second matrix is in $M_{2m}^0$, so we can collapse the integral and the summation over those matrices and find that the integral $I(\varphi,w, s_1, s_2)$ is equal to
\begin{align*}
   \sum_{\delta_1\in N_{2m-1}(F)\backslash GL_{2m-1}(F)}\int\limits_{M_{2m-1}^0(F)U^0_{2m+1}(\mathbb{A})Z(\mathbb{A})\backslash G(\mathbb{A})}W_{\varphi}(\begin{pmatrix}
    \delta_1 & &  \\
             & 1 & \\  
             &   & 1
\end{pmatrix}g)f_{w}(\gamma_1^{-1}g)f_{s_1,s_2}(\gamma_2g)dg,
\end{align*}
where $M_{2m-1}^0\subset M_{2m}^0$ is embedded in the submatrix of the upper-left corner.

We can apply the same procedure to the unipotent subgroup $U_{2m}^0$ whose elements are of the form
$$\begin{pmatrix}
           I_{2m-1}  & v_{2m-1}  & 0 \\
             & 1 & 0\\  
             &   & 1
\end{pmatrix}.$$
And after $2m$ times, we are left with a single integral
$$\int\limits_{U^0_{1}(\mathbb{A})\cdots U^0_{2m}(\mathbb{A})U^0_{2m+1}(\mathbb{A})Z(\mathbb{A})\backslash G(\mathbb{A})}W_{\varphi}(g)f_{w}(\gamma_1^{-1}g)f_{s_1,s_2}(\gamma_2g)dg.$$
Since $U^0_{1}(\mathbb{A})\cdots U^0_{2m}(\mathbb{A})U^0_{2m+1}(\mathbb{A})=N_1(\mathbb{A})$, the computation of unfolding is completed.

\end{proof}

{\renewcommand{\thetheorem}{3.1 B}
\begin{theorem}\label{3.1B}
For $\operatorname{Re}(w)$, $\operatorname{Re}(s_1)$, $\operatorname{Re}(s_2)$, $\operatorname{Re}(2s_1+s_2-w)$ and $\operatorname{Re}(mw+s_1-ms_2)$ are all sufficiently large, the integral ~\eqref{global int} of the pair $(P_{m+1,m},P_{m,m,1})$ is convergent and it unfolds to
    $$I(\varphi,w, s_1, s_2)=\int_{N_1(\mathbb{A})Z(\mathbb{A})\backslash GL_{2m+1}(\mathbb{A})}W_{\varphi}(g)f_w(\gamma_2g)f_{s_1,s_2}(\gamma_1^{-1}g)dg,$$
    where $N_1$ is the same as Theorem \ref{main theorem}. 
\end{theorem}
}
\begin{proof}
    By the same unfolding computation as in Theorem \ref{main theorem} with the Lemma \ref{lemma2.1B}.

\end{proof}

It follows from the Theorem \ref{main theorem} and \ref{3.1B} that $I(\varphi,w, s_1, s_2)$ is factorizable. More precisely, let $\pi=\otimes_{v}\pi_{v}$, $f_w=\otimes_vf_{w,v}$ and $f_{s_1,s_2}=\otimes_vf_{s_1,s_2,v}$ be the restricted pure tensors. If $\varphi\in \pi$ is chosen so that $W_{\varphi}=\otimes_vW_v$, then 
$$I(\varphi,w, s_1, s_2)=\prod_vI_{loc}(\varphi,w, s_1, s_2).$$

\section{The Unramified Computations}

In this section, we shall compute the unramified local integral. Now, let $F$ be a local nonarchimedean field, $\mathcal{O}_F$ its ring of integers, $p$ its uniformizer and $q$ be the number of elements of residue field of $F$. Since in this section we only encounter the $F$-points of algebraic groups, so we suppress $'(F)'$. Let $\pi$ be an unramified irreducible generic representation of $GL_{2m+1}$. Let $W(g)$ be the normalized spherical vector in the Whittaker model of $\pi$, i.e. $W(gk)=W(g)$ and $W(1)=1$ for all $k\in GL_{2m+1}(\mathcal{O}_F)$ the maximal compact subgroup of $GL_{2m+1}$. Given a torus element $t=\text{diag}(p^{\lambda_1},p^{\lambda_2},\cdots,p^{\lambda_{2m+1}}),$ we recall the Shintani formula $$\delta_B^{-\frac{1}{2}}(t)W(t)=s_{\lambda}(t_{\pi}),$$ 
where $t_{\pi}$ is the Satake parameter of $\pi$ and $s_{\lambda}$ is the Schur function of dominant weight $\lambda=(\lambda_1,\lambda_2,\cdots,\lambda_{2m+1})$, otherwise it is 0. We choose the normalized sections in the local induced representations, i.e. $f_w(k)=1$ and $f_{s_1,s_2}(k)=1$ for all $k\in GL(\mathcal{O}_F)$. We let
$$\zeta(s)=\frac{1}{1-q^{-s}}$$
be the local zeta function. Finally, we also write $Y_{2k+1}=T_1T_3^k,$ for $k=0,1,\cdots,m$ and $Y_{2k}=T_3^k,$ for $k=1,\cdots,m$.
    
\subsection{Computation of the Zeta-Integral Side}
By Theorem \ref{main theorem} or \ref{3.1B}, at the unramified places, the local integral is 
$$I=I_{loc}(\varphi,w, s_1, s_2)=\int_{N_1Z\backslash GL_{2m+1}}W(g)f_w(\gamma_1^{-1}g)f_{s_1,s_2}(\gamma_2g)dg.$$\label{Loc int}
In the following, we shall treat the pair $(P_{m,m+1},P_{m,1,m})$ in detail. By the Iwasawa decomposition, we can write $g=utk$ with $u\in N$, $t\in T$ and $k\in K=GL_{2m+1}(\mathcal{O}_F)$ and get
\begin{align*}
    I=\int\limits_{Z\backslash T}\int\limits_{N_1\backslash N}\psi_N(u)W(t)f_w(\gamma_1^{-1}ut)f_{s_1,s_2}(\gamma_2ut)\delta_B^{-1}(t)dudt
\end{align*}
Conjugating $t$ to the left and by the invariance of $f_w$ and $f_{s_1,s_2}$ and then changing the variable $u\leftrightarrow t^{-1}ut$, we have the following.
\begin{align}\label{(2)}
    I&=\int\limits_{Z\backslash T}\int\limits_{N_1\backslash N}\psi_N(u)W(t)f_w(\gamma_1^{-1}ut)f_{s_1,s_2}(\gamma_2ut)\delta_B^{-1}(t)dudt\nonumber\\
    &=\int\limits_{Z\backslash T}\int\limits_{N_1\backslash N}\psi_N(u)W(t)f_w(\gamma_1^{-1}t^{-1}ut)f_{s_1,s_2}(\gamma_2t^{-1}ut)\delta_P^w(\gamma_1^{-1}t\gamma_1)(\delta_{P_{m,m+1}}^{s_1}\cdot\delta_{P_{m+1,m}}^{s_2})(\gamma_2t\gamma_2^{-1})\delta_B^{-1}(t)dudt\nonumber\\
    &=\int\limits_{Z\backslash T}W(t)J(t)\delta_P^w(\gamma_1^{-1}t\gamma_1)(\delta_{P_{m,m+1}}^{s_1}\cdot\delta_{P_{m+1,m}}^{s_2})(\gamma_2t\gamma_2^{-1})\delta_B^{-1}(t)\delta_{N_1\backslash N}(t)dt\nonumber\\
&=\int\limits_{Z\backslash T}(\delta_B^{-\frac{1}{2}}(t)W(t))J(t)\delta_P^w(\gamma_1^{-1}t\gamma_1)(\delta_{P_{m,m+1}}^{s_1}\cdot\delta_{P_{m+1,m}}^{s_2})(\gamma_2t\gamma_2^{-1})\delta_B^{-\frac{1}{2}}(t)\delta_{N_1\backslash N}(t)dt
\end{align}
where
\begin{align*}
J(t)=\int\limits_{N_1\backslash N}f_w(\gamma_1^{-1}u)f_{s_1,s_2}(\gamma_2u)\psi_N(tut^{-1})du.    
\end{align*}
\begin{lemma}\label{lemma4.1}
    Let $X_{2i+1}=q^{m-(2m+1)w}, i=0,1,\cdots,m$, $X_{2i}=q^{m-(2m+1)(s_1+s_2)}, i=1,2,\cdots,m-1$ and $X_{2m}=q^{m-(2m+1)s_2}$ and $\ell_i=\lambda_i-\lambda_{i+1}$. Then the integral
\begin{align*}
J(t)=\frac{1}{\zeta\!\left((2m+1)s_2\right)}
\prod_{i=0}^{m-1}\frac{1}{\zeta\!\left((2m+1)w-i\right)}
\prod_{i=1}^{m-1}\frac{1}{\zeta\!\left((2m+1)(s_1+s_2)-i\right)}\prod_{j=1}^{2m}
\frac{1-X_j^{\ell_j+1}}{1-X_j}.
\end{align*}
\end{lemma}
\begin{proof} 
First, we have a unique decomposition of $N=N_1N_oN_e$, where $N_o$ (resp. $N_e$) is the unipotent subgroup whose entries are supported at the position $(i,j)$ for $i$ is odd and $j$ is even (resp. $i$ is even and $j$ is odd). Therefore, as varieties, we have $N_1\backslash N\cong N_o\times N_e$ and also the corresponding decomposition of measures. On the other hand, we also have $\gamma_1^{-1}u_e\gamma_1\in P_{m,m+1}$ and $\gamma_2u_o\gamma_2^{-1}\in P_{m,1,m}$ and therefore 
$$f_w(\gamma_1^{-1}u_ou_e)=f_w(\gamma_1^{-1}u_e^{-1}u_ou_e),
\qquad
f_{s_1,s_2}(\gamma_2u_ou_e)=f_{s_1,s_2}(\gamma_2u_e).
$$
After changing the variables, the integral reduces to
\begin{align*}
    J(t)=&\int_{N_o}\int_{N_e}f_w(\gamma_1^{-1}u_ou_e)f_{s_1,s_2}(\gamma_2u_ou_e)\psi_N(tu_ou_et^{-1})du_edu_o\\
    =&\int_{N_o}f_w(\gamma_1^{-1}u_e^{-1}u_ou_e)\psi_N(tu_e^{-1}u_ou_et^{-1})du_o\int_{N_e}f_{s_1,s_2}(\gamma_2u_e)\psi_N(tu_et^{-1})du_e\\
    =&\int_{N_o}f_w(\gamma_1^{-1}u_o)\psi_N(tu_ot^{-1})du_o\int_{N_e}f_{s_1,s_2}(\gamma_2u_e)\psi_N(tu_et^{-1})du_e.
\end{align*}

Next, we shall compute two integrals 
\begin{align}\label{(3)}
    J_o(t)=\int_{N_o}f_w(\gamma_1^{-1}u)\psi_N(tut^{-1})du,
\end{align}
and
\begin{align}\label{(4)}
    J_e(t)=\int_{N_e}f_{s_1,s_2}(\gamma_2u)\psi_N(tut^{-1})du.
\end{align}
Starting with (\ref{(3)}), we can write the matrix $u$ in $N_o$,

$$
u=
\begin{pmatrix}
1&x_{11}&0&x_{12}&\cdots&0&x_{1,m}&0\\
0&1&0&0&\cdots&0&0&0\\
0&0&1&x_{22}&\cdots&0&x_{2,m}&0\\
0&0&0&1&\cdots&0&0&0\\
\vdots&&&&\ddots&&&\vdots\\
0&0&0&0&\cdots&1&x_{mm}&0\\
0&0&0&0&\cdots&0&1&0\\
0&0&0&0&\cdots&0&0&1
\end{pmatrix}, \qquad
\gamma_1^{-1}u=
\left(
\begin{array}{cccccccc}
0&1&0&0&\cdots&0&0&0\\
0&0&0&1&\cdots&0&0&0\\
\vdots&&&&\ddots&&&\vdots\\
0&0&0&0&\cdots&0&1&0\\ \hline
1&x_{11}&0&x_{12}&\cdots&0&x_{1,m}&0\\
0&0&1&x_{22}&\cdots&0&x_{2,m}&0\\
\vdots&&&&\ddots&&&\vdots\\
0&0&0&0&\cdots&1&x_{mm}&0\\
0&0&0&0&\cdots&0&0&1
\end{array}
\right).
$$
By using the Iwasawa decomposition, we have 
$$\gamma_1^{-1}u=\begin{pmatrix}
    A & *\\
    0     & C
\end{pmatrix}k,\mbox{ where }\begin{pmatrix}
    A & *\\
    0     & C
\end{pmatrix}\in P_{m,m+1}\mbox{ and }k\in GL_{2m+1}(\mathcal{O}_F).$$
We have $f_w(\gamma_1^{-1}u)=|\det(A)|^{(m+1)w}|\det(C)|^{-mw}=|\det(C)|^{-(2m+1)w}$
 since $|\det(\gamma_1^{-1}u)|=1$.

Let $M_{k}$ be the maximum absolute value of the \(k\times k\) minor formed by taking the rows from $m+1$ to $m+k$ and any \(k\) columns of $\gamma_1^{-1}u$, $k=1,2,\cdots,m+1$. We claim that 
$$f_w(\gamma_1^{-1}u)=M_{m+1}^{-(2m+1)w}.$$
Indeed, let $m_{m+1}$ be any such \((m+1)\times(m+1)\) minor, then $|m_{m+1}|=|\det(C)||\det(k')|$, where $k'$ is an \((m+1)\times(m+1)\) submatrix of $k$ and therefore $|m_{m+1}|\le|\det(C)|$. On the other hand, since $k$ is invertible, so there exist $m+1$ linearly independent columns, then take the last $m+1$ rows we get a $k'$ with $|\det(k')|=1$.

Since a non-zero \((m+1)\times(m+1)\) minor must contain the last column of $\gamma_1^{-1}u$, so we let $M_m$ be the maximum absolute value of the \(m\times m\) minor formed by taking the rows $m+1, m+2,\cdots, 2m $ and any $m$ columns of $\gamma_1^{-1}u$. We have that $M_{m+1}=M_m$.

By the definition of $\psi_N$, we have 
$$\psi_N(tut^{-1})=\psi(\sum_{i=1}^{m}\frac{t_{2i-1}}{t_{2i}}x_{ii}).$$
If we write $x_j=(x_{1j},x_{2j},\cdots,x_{jj})^t$, as the $x$-part of the columns in $\gamma_1^{-1}u$. The integral $J_o(t)$ can be written as
\begin{align*}
    &\int_{F^{\binom m2}}\psi(\sum_{i=1}^{m-1}\frac{t_{2i-1}}{t_{2i}}x_{ii}) \int_{F^{m}}M_m^{-(2m+1)w}\psi(\frac{t_{2m-1}}{t_{2m}}x_{m,m})dx_{m}du'\\
    =&\int_{F^{\binom m2}}\psi(\sum_{i=1}^{m-1}\frac{t_{2i-1}}{t_{2i}}x_{ii})\int_F\psi(\frac{t_{2m-1}}{t_{2m}}x)\int_{F^{m-1}}M_m^{-(2m+1)w}dx_{1m}\cdots dx_{m-1,m}dxdu'.
\end{align*}
To compute the innermost integral, we first observe that there are three classes of \(m\times m\) minors, the first one is that $m_m$ contains only $2m-1$ column, so we have $max\{|m_m|\}=M_{m-1}$. The second one is that $m_m$ contains only $2m$ column and we have $max\{|m_m|\}=|x_{mm}|M_{m-1}$. The last one is \(m\times m\) minor contains both $2m-1$ and $2m$ columns, in this case we can choose $m-1$ columns $b_1,b_2,\cdots,b_{m-1}$ from the first $2m-1$ columns so that they form an $m_{m-1}$ such that $|\det(m_{m-1})|=M_{m-1}$. On the  other hand, if we replace the $j$-th column of $m_{m-1}$ by $(x_{1m},x_{2m},\cdots,x_{m-1,m})^t$ and denote the resulting minor by $m^j_{m-1}$, we will have that $|m^j_{m-1}|=|z_j|M_{m-1}$ because of the Cramer's rule. Therefore,
$$M_m=max\{M_{m-1},|x_{mm}|M_{m-1}, |z_j|M_{m-1}, j=1,2\cdots,m-1\}.$$
Let $A=max\{1,|x_{mm}|\}$ and substitute the variables $(z_1,z_2,\cdots,z_{m-1})\leftrightarrow (x_{1m},x_{2m},\cdots,x_{m-1,m})$, we have 
\begin{align*}
    &\int_{F^{m-1}}M_m^{-(2m+1)w}dx_{1m}\cdots dx_{m-1,m}\\
    =&M_{m-1}^{1-(2m+1)w}\int_{F^{m-1}}max\{A,|z_1|,|z_2|,\cdots |z_{m-1}|\}^{-(2m+1)w}dz\\
    =&M_{m-1}^{1-(2m+1)w}\left(A^{(m-1)-(2m+1)w}+\sum_{i=1}^{\infty}(Aq^i)^{-(2m+1)w}\int\cdots\int_{max|z_i|=Aq^i}dz_1\cdots dz_{m-1}\right)\\
    =&M_{m-1}^{1-(2m+1)w}A^{(m-1)-(2m+1)w}\left(1+\sum_{i=1}^{\infty}(q^i)^{-(2m+1)w}((q^i)^{m-1}-(q^{i-1})^{m-1}) \right)\\
    =&M_{m-1}^{1-(2m+1)w}A^{(m-1)-(2m+1)w}\left(1+(1-q^{-(m-1)})\sum_{i=1}^{\infty}(q^{(m-1)-(2m+1)w})^i\right)\\
    =&M_{m-1}^{1-(2m+1)w}A^{(m-1)-(2m+1)w}\frac{1-q^{-(2m+1)w}}{1-q^{(m-1)-(2m+1)w}}\\
    =&M_{m-1}^{1-(2m+1)w}A^{(m-1)-(2m+1)w}\frac{\zeta((2m+1)w-m+1)}{\zeta((2m+1)w)}.
\end{align*}
The middle integral is
\begin{align*}
    &\int_F\psi(\frac{t_{2m-1}}{t_{2m}}x)max\{1,|x|\}^{(m-1)-(2m+1)w}dx\\
    =&\int_{|x|\le 1}dx+\int_{|x|>1}\psi(\frac{t_{2m-1}}{t_{2m}}x)|x|^{(m-1)-(2m+1)w}dx\\
    =&1+\sum_{i=1}^{\infty}q^{(m-(2m+1)w)i}\int\limits_{|\epsilon|=1}\psi(p^{\ell_{2m-1}-i}\epsilon)d\epsilon\\
    =&1+(1-q^{-1})\sum_{i=1}^{\ell_{2m-1}}q^{(m-(2m+1)w)i}-q^{-1}q^{(m-(2m+1)w)(\ell_{2m-1}+1)}\\
    =&\frac{1}{\zeta((2m+1)w-m+1)}\frac{1-(q^{m-(2m+1)w})^{\ell_{2m-1}+1}}{1-q^{m-(2m+1)w}}.
\end{align*}
Thus, for the two inner integrals, we have
\begin{align*}
    &\int_F\psi(\frac{t_{2m-1}}{t_{2m}}x)\int_{F^{m-1}}M_m^{-(2m+1)w}dx_{1m}\cdots dx_{m-1,m}dx\\
    =&\frac{1}{\zeta((2m+1)w)}\frac{1-(q^{m-(2m+1)w})^{\ell_{2m-1}+1}}{1-q^{m-(2m+1)w}}M_{m-1}^{1-(2m+1)w}.
\end{align*}
Hence
\begin{align*}
    &\int_{F^{\binom m2}}\psi(\sum_{i=1}^{m-1}\frac{t_{2i-1}}{t_{2i}}x_{ii}) \int_{F^{m}}M_m^{-(2m+1)w}\psi(\frac{t_{2m-1}}{t_{2m}}x_{m,m})dx_{m}du'\\
    =&\frac{1}{\zeta((2m+1)w)}\frac{1-(q^{m-(2m+1)w})^{\ell_{2m-1}+1}}{1-q^{m-(2m+1)w}}\int_{F^{\binom m2}}\psi(\sum_{i=1}^{m-1}\frac{t_{2i-1}}{t_{2i}}x_{ii})M_{m-1}^{1-(2m+1)w}du'.
\end{align*}
We can repeat the above steps for the last integral, i.e. write
\begin{align*}
    &\int_{F^{\binom m2}}\psi(\sum_{i=1}^{m-1}\frac{t_{2i-1}}{t_{2i}}x_{ii})M_{m-1}^{1-(2m+1)w}du'\\
    =&\int_{F^{\binom {m-1}2}}\psi(\sum_{i=1}^{m-2}\frac{t_{2i-1}}{t_{2i}}x_{ii}) \int_{F^{m-1}}M_{m-1}^{1-(2m+1)w}\psi(\frac{t_{2m-3}}{t_{2m-2}}x_{m-1,m-1})dx_{m-1}du''\\
    =&\frac{1}{\zeta((2m+1)w-1)}\frac{1-(q^{m-(2m+1)w})^{\ell_{2m-3}+1}}{1-q^{m-(2m+1)w}}\int_{F^{\binom {m-1}2}}\psi(\sum_{i=1}^{m-2}\frac{t_{2i-1}}{t_{2i}}x_{ii})M_{m-2}^{2-(2m+1)w}du''.
\end{align*}
Finally, after $m$ steps, we get 
\begin{align}
    J_o(t)=\prod_{i=0}^{m-1}\frac{1}{\zeta\!\left((2m+1)w-i\right)}\prod_{i=1}^{m}\frac{1-(q^{m-(2m+1)w})^{\ell_{2i-1}+1}}{1-q^{m-(2m+1)w}}.
\end{align}
Next, (\ref{(4)}) is computed in the same way. We first reduce $f_{s_1,s_2}(\gamma_2u)$. The matrix $u\in N_e$ we have
$$
u=
\begin{pmatrix}
1&0&0&0&0&\cdots&0&0\\
0&1&x_{11}&0&x_{12}&\cdots&0&x_{1,m}\\
0&0&1&0&0&\cdots&0&0\\
0&0&0&1&x_{22}&\cdots&0&x_{2,m}\\
0&0&0&0&1&\cdots&0&0\\
\vdots&&&&&\ddots&&\vdots\\
0&0&0&0&0&\cdots&1&x_{mm}\\
0&0&0&0&0&\cdots&0&1
\end{pmatrix},
\qquad
\gamma_2u=
\left(
\begin{array}{cccccccc}
1&0&0&0&0&\cdots&0&0\\
0&0&1&0&0&\cdots&0&0\\
\vdots&&&&&&&\vdots\\
0&0&0&0&0&\cdots&0&1\\ \hline
0&1&x_{11}&0&x_{12}&\cdots&0&x_{1,m}\\
0&0&0&1&x_{22}&\cdots&0&x_{2,m}\\
\vdots&&&&&&&\vdots\\
0&0&0&0&0&\cdots&1&x_{mm}
\end{array}
\right).
$$
We apply the same notation $M_k$ for the matrix $\gamma_2u$ and get
$$f_{s_1,s_2}(\gamma_2u_e)=M_{m+1}^{-(2m+1)s_1}\,M_m^{-(2m+1)s_2}=M_{m-1}^{-(2m+1)s_1}\,M_m^{-(2m+1)s_2}.$$
The last identity is because the $(m+1)\times (m+1)$ minor formed from last $m+1$ rows must contain $m+1$-th row and $2m$-th column. So the integral $J_e(t)$ reduces
\begin{align*}
    &\int_{F^{\binom m2}}M_{m-1}^{-(2m+1)s_1}\psi(\sum_{i=0}^{m-1}\frac{t_{2i}}{t_{2i+1}}x_{ii}) \int_{F^{m}}M_m^{-(2m+1)s_2}\psi(\frac{t_{2m}}{t_{2m+1}}x_{m,m})dx_{m}du'\\
    =&\int_{F^{\binom m2}}M_{m-1}^{-(2m+1)s_1}\psi(\sum_{i=0}^{m-1}\frac{t_{2i}}{t_{2i+1}}x_{ii})\int_F\psi(\frac{t_{2m}}{t_{2m+1}}x)\int_{F^{m-1}}M_m^{-(2m+1)s_2}dx_{1m}\cdots dx_{m-1,m}dxdu'.
\end{align*}
Therefore the inner two integrals are the same as the odd case with a different parameter $-(2m+1)s_2$. So the above is equal to
\begin{align*}
    &\int_{F^{\binom m2}}M_{m-1}^{-(2m+1)s_1}\psi(\sum_{i=0}^{m-1}\frac{t_{2i}}{t_{2i+1}}x_{ii})\int_F\psi(\frac{t_{2m}}{t_{2m+1}}x)\int_{F^{m-1}}M_m^{-(2m+1)s_2}dx_{1m}\cdots dx_{m-1,m}dxdu'\\
    =&\frac{1}{\zeta((2m+1)s_2)}\frac{1-(q^{m-(2m+1)s_2})^{\ell_{2m}+1}}{1-q^{m-(2m+1)s_2}}\int_{F^{\binom m2}}M_{m-1}^{1-(2m+1)(s_1+s_2)}\psi(\sum_{i=1}^{m-1}\frac{t_{2i}}{t_{2i+1}}x_{ii})du'.
\end{align*}
Now, the last integral is equal to
\begin{align*}
    \prod_{i=1}^{m-1}\frac{1}{\zeta\!\left((2m+1)(s_1+s_2)-i\right)}\prod_{i=1}^{m-1}\frac{1-(q^{m-(2m+1)(s_1+s_2)})^{\ell_{2i}+1}}{1-q^{m-(2m+1)(s_1+s_2)}}.
\end{align*}
Thus,
\begin{align}
    J_e(t)=\frac{1}{\zeta((2m+1)s_2)}\prod_{i=1}^{m-1}&\frac{1}{\zeta\!\left((2m+1)(s_1+s_2)-i\right)}\nonumber\\
    &\times\prod_{i=1}^{m-1}\frac{1-(q^{m-(2m+1)(s_1+s_2)})^{\ell_{2i}+1}}{1-q^{m-(2m+1)(s_1+s_2)}}\frac{1-(q^{m-(2m+1)s_2})^{\ell_{2m}+1}}{1-q^{m-(2m+1)s_2}}.
\end{align}
Finally, if we let $X_i$ be as in Lemma \ref{lemma4.1} and the product $J_o(t)J_e(t)$ gives the claim.

\end{proof}

We denote by 
$$Z_m(w,s_1,s_2)=\frac{1}{\zeta\!\left((2m+1)s_2\right)}
\prod_{i=0}^{m-1}\frac{1}{\zeta\!\left((2m+1)w-i\right)}
\prod_{i=1}^{m-1}\frac{1}{\zeta\!\left((2m+1)(s_1+s_2)-i\right)}.$$
Then we have
\begin{proposition}\label{prop4.2}
   With the same notation as Lemma \ref{lemma4.1}, and let $T_1=q^{mw-m(s_1+s_2)-s_1}$, $T_2=q^{m-mw-m(s_1+s_2)-s_2}$, $T_3=q^{s_2-s_1-w}$. Then the local integral
    \begin{align*}
        I_{loc}(\varphi,w, s_1, s_2)=Z_m(w,s_1,s_2)\sum_{\lambda,\lambda_n=0}s_{\lambda}(t_{\pi})\prod_{j=1}^{2m}
Y_j^{\ell_j}\frac{1-X_j^{\ell_j+1}}{1-X_j}.
    \end{align*}
\end{proposition}
\begin{proof}
By the integral (\ref{(2)}), let 
$$t=\text{diag}(t_1,t_2,\cdots,t_{2m+1}=1)\in Z\backslash T.$$
We shall compute 
$$\delta_P^w(\gamma_1^{-1}t\gamma_1)(\delta_{P_{m,m+1}}^{s_1}\cdot\delta_{P_{m+1,m}}^{s_2})(\gamma_2t\gamma_2^{-1})\delta_B^{-\frac{1}{2}}(t)\delta_{N_1\backslash N}(t).$$
First, it is easy to compute
$$
\delta_B(t)=\prod_{j=1}^{2m}\left|\frac{t_j}{t_{j+1}}\right|^{j(2m+1-j)},
\qquad
\delta_{N_1\backslash N}(t)=\prod_{j=1}^{2m}\left|\frac{t_j}{t_{j+1}}\right|^{j(2m+1-j)/2}.
$$
Therefore, we reduce to compute $\delta_P^w(\gamma_1^{-1}t\gamma_1)(\delta_{P_{m,m+1}}^{s_1}\cdot\delta_{P_{m+1,m}}^{s_2})(\gamma_2t\gamma_2^{-1}).$
Now by the definition of $\gamma_1$ and $\gamma_2$ we have 

$$\gamma_1^{-1}t\gamma_1=\operatorname{diag}(t_2,t_4,\ldots,t_{2m}\mid t_1,t_3,\ldots,t_{2m+1})$$
and 
$$\gamma_2t\gamma_2^{-1}=\operatorname{diag}\bigl(
t_1,t_3,\ldots,t_{2m-1}\mid t_{2m+1}\mid t_2,t_4,\ldots,t_{2m}
\bigr).$$

So we have 
$$\delta_P^w(\gamma_1^{-1}t\gamma_1)=\prod_{i=1}^m|t_{2i}|^{(m+1)w}\prod_{j=0}^{m-1}|t_{2j+1}|^{-mw},
$$
$$
\delta_{P_{m,m+1}}^{s_1}(\gamma_2t\gamma_2^{-1})=\prod_{i=1}^m|t_{2i}|^{-ms_1}\prod_{j=0}^{m-1}|t_{2j+1}|^{(m+1)s_1},
$$
and
$$
\delta_{P_{m+1,m}}^{s_2}(\gamma_2t\gamma_2^{-1})=\prod_{i=1}^m|t_{2i}|^{-(m+1)s_2}\prod_{j=0}^{m-1}|t_{2j+1}|^{ms_2}.
$$
Thus $\delta_P^w(\gamma_1^{-1}t\gamma_1)(\delta_{P_{m,m+1}}^{s_1}\cdot\delta_{P_{m+1,m}}^{s_2})(\gamma_2t\gamma_2^{-1})$ is equal to 
$$
\prod_{i=1}^{m}\left|\frac{t_{2i-1}}{t_{2i}}\right|^{-mw+m(s_1+s_2)+s_1}\prod_{j=1}^{m}|t_{2j}|^{s_1-s_2+w}.
$$
If we write
$$|t_{2j}|=\prod_{k=2j}^{2m}\left|\frac{t_{k}}{t_{k+1}}\right|,$$
by the definition of $t$ and $\left|\dfrac{t_i}{t_{i+1}}\right|=q^{-\ell_i}$, we have
\begin{align*}
    &\prod_{i=1}^{m}\left|\frac{t_{2i-1}}{t_{2i}}\right|^{-mw+m(s_1+s_2)+s_1}\prod_{j=1}^{m}|t_{2j}|^{s_1-s_2+w}\\
    =&\prod_{i=1}^{m}(q^{mw-m(s_1+s_2)-s_1})^{\ell_{2i-1}}(q^{s_2-s_1-w})^{(\ell_2+\ell_3+\cdots+\ell_{2m})+(\ell_4+\cdots+\ell_{2m})+\cdots+\ell_{2m}}\\
    =&Y_1^{\ell_1}Y_2^{\ell_2}Y_3^{\ell_3}\cdots Y_{2m}^{\ell_{2m}}.
\end{align*}
Finally, by Lemma \ref{lemma4.1} and Shintani's formula, we have 
\begin{align*}
    I=Z_m(w,s_1,s_2)\sum_{\lambda,\lambda_n=0}s_{\lambda}(t_{\pi})Y_1^{\ell_1}Y_2^{\ell_2}Y_3^{\ell_3}\cdots Y_{2m}^{\ell_{2m}}\prod_{j=1}^{2m}
\frac{1-X_j^{\ell_j+1}}{1-X_j}.
\end{align*}

\end{proof}
For the pair $(P_{m+1,m},P_{m,m,1})$ we have the following
{\renewcommand{\thelemma}{4.1 B}
\begin{lemma}\label{lemma4.1B}
    Let $X_{2i-1}=q^{m-(2m+1)s_2}$, $X_{2i}=q^{m-(2m+1)w}, i=1,2,\cdots,m$. Then the integral
\begin{align*}
J^1(t)=
\prod_{i=0}^{m-1}\frac{1}{\zeta\!\left((2m+1)w-i\right)}
\prod_{i=0}^{m-1}\frac{1}{\zeta\!\left((2m+1)s_2-i\right)}\prod_{j=1}^{2m}
\frac{1-X_j^{\ell_j+1}}{1-X_j}.
\end{align*}
\end{lemma}}
{\renewcommand{\theproposition}{4.2 B}
\begin{proposition}\label{prop4.2B}
   Let $Z^1_m(w,s_2)$ be the product of zeta factors in Lemma \ref{lemma4.1B}, and let $T_1=q^{ms_2-mw-s_1}$, $T_2=q^{m-ms_2-mw-(s_1+s_2)}$, $T_3=q^{-s_2+w-2s_1}$. Then the local integral
    \begin{align*}
        I^1_{loc}(\varphi,w, s_1, s_2)=Z^1_m(w,s_2)\sum_{\lambda,\lambda_n=0}s_{\lambda}(t_{\pi})\prod_{j=1}^{2m}
Y_j^{\ell_j}\frac{1-X_j^{\ell_j+1}}{1-X_j}.
    \end{align*}
\end{proposition}
}
The proofs of Lemma \ref{lemma4.1B} and Proposition \ref{prop4.2B} are parallel to those of lemma \ref{lemma4.1} and Proposition \ref{prop4.2} respectively, we skip the detailed computations. 

\subsection{Computation of the Local $L$-function Side}

In this section, we shall compute the local $L$-function side. All notations are the same as before. Let $t_{\pi}=diag(\alpha_1,\alpha_2,\cdots,\alpha_{2m+1}),$ where $\alpha_1\alpha_2\cdots\alpha_{2m+1}=1$ be the Satake parameter, we shall define the following local L-functions,
$$L(T_1, \pi, Std)=\prod_{i=1}^{2m+1}\frac{1}{1-\alpha_iT_1},$$
$$L(T_2, \pi, Std^{\vee})=\prod_{i=1}^{2m+1}\frac{1}{1-\alpha_i^{-1}T_2},$$
$$L(T_3, \pi, \wedge^2)=\prod_{1\le i<j\le 2m+1}\frac{1}{1-\alpha_i\alpha_jT_3}.$$
In the following, we let $Y_{2k+1}=T_1T_3^k,$ for $k=0,1,\cdots,m$ and $Y_{2k}=T_3^k,$ for $k=1,\cdots,m$.
\renewcommand{\thelemma}{4.3}
{\begin{lemma}\label{lemma4.3}
     Let $\nu=(\nu_1,\cdots,\nu_{2m+1})$ be a partition, and let $\ell_i=\nu_i-\nu_{i+1}$, $i=1,2,\cdots,2m$. Then
    \begin{align*}
        \sum_{\nu,\nu_{2m+1}=0}s_{\nu}(t_{\pi})\left(\frac{Y_{2m}^{\ell_{2m}+1}-T_2^{\ell_{2m}+1}}{Y_{2m}-T_2}\right)\prod_{i=1}^{2m-1}&
\frac{Y_{i}^{\ell_i+1}-(T_2Y_{i+1})^{\ell_i+1}}{Y_i-T_2Y_{i+1}}=\\
&(1-T_1T_2)L(T_2, \pi, Std^{\vee})\sum_{\mu,\mu_{2m+1}=0}s_{\mu}(t_{\pi})\prod_{j=1}^{2m}Y_j^{\mu_i-\mu_{i+1}}.
    \end{align*}
\end{lemma}}
\begin{proof}
For a tuple $x=(x_1,x_2,\cdots,x_{2m+1})$, we shall denote by $x^{-1}=(x_1^{-1},x_2^{-1},\cdots,x_{2m+1}^{-1})$ and let $h_k(x)$ be the complete symmetric polynomial of degree $k$ with $2m+1$ variables. We also have
\begin{align*}
    \prod_{i=1}^{2m+1}\frac{1}{1-\alpha_i^{-1}T_2}=\sum_{k=0}^{\infty}h_k(t_{\pi}^{-1})T_2^k.
\end{align*}
Now we have 
\begin{align*}
    L(T_2, \pi, Std^{\vee})\sum_{\mu,\mu_{2m+1}=0}s_{\mu}(t_{\pi})\prod_{j=1}^{2m}Y_j^{\mu_i-\mu_{i+1}}=\sum_{\mu,\mu_{2m+1}=0}\sum_{k=0}^{\infty}s_{\mu}(t_{\pi})h_k(t_{\pi}^{-1})T_2^k\prod_{j=1}^{2m}Y_j^{\mu_i-\mu_{i+1}}.
\end{align*}
We now compute $s_{\mu}(x)h_k(x^{-1})$. Use Pieri's rule, see \cite{Ful1991}, page 455. We let 
$$\mu^*=(\mu_1-\mu_{2m+1},\mu_1-\mu_{2m},\cdots,\mu_1-\mu_1=0).$$
Then we have that $s_{\mu^*}(x^{-1})=(x_1x_2\cdots x_{2m+1})^{-\mu_1}s_{\mu}(x)$ and therefore,
\begin{align*}
    (x_1x_2\cdots x_{2m+1})^{-\mu_1}s_{\mu}(x)h_k(x^{-1})=s_{\mu^*}(x^{-1})h_k(x^{-1})&=\sideset{}{'}\sum_{\nu^*}s_{\nu^*}(x^{-1})\\
    &=\sideset{}{'}\sum_{\nu}(x_1x_2\cdots x_{2m+1})^{-\nu_1^*}s_{\nu}(x)
\end{align*}
where the summation is over all partitions $\nu^*=(\nu_1^*,\nu_2^*,\cdots,\nu_{2m+1}^*)$ satisfying $\nu_1^*\ge\mu_1-\mu_{2m+1}\ge\nu_2^*\ge\mu_1-\mu_{2m}\ge,\cdots,\ge\nu_{2m+1}^*\ge0$, and the last summation is over all partitions $\nu=(\nu_1,\nu_2,\cdots,\nu_{2m+1})$, where $\nu_i=\nu_1^*-\nu_{2m+2-i}^*$. Therefore, if we let $x=t_{\pi}$, the above
\begin{align*}
    &=\sum_{\mu,\mu_{2m+1}=0}\sum_{k=0}^{\infty}s_{\mu}(t_{\pi})h_k(t_{\pi}^{-1})T_2^k\prod_{j=1}^{2m}Y_j^{\mu_j-\mu_{j+1}}\\
    &=\sum_{\mu,\mu_{2m+1}=0}\sum_{|\nu^*/\mu^*|=0}^{\infty}\left(\sideset{}{'}\sum_{\nu}s_{\nu}(t_{\pi})\right)T_2^{|\nu^*/\mu^*|}\prod_{j=1}^{2m}Y_j^{\mu_j-\mu_{j+1}}\\
    &=\sum_{\nu,\nu_{2m+1}=0}s_{\nu}(t_{\pi})\sum_{|\nu^*/\mu^*|=0}^{\infty}\sideset{}{'}\sum_{\mu,\mu_{2m+1}=0}T_2^{|\nu^*/\mu^*|}\prod_{j=1}^{2m}Y_j^{\mu_j-\mu_{j+1}}.
\end{align*}
Next, let $r=\nu_1^*-\mu_1$ and $\mu_i=\nu_i+k_i-r$, $i=1,2,\cdots,2m$, then the above
\begin{align*}
    &=\sum_{\nu,\nu_{2m+1}=0}s_{\nu}(t_{\pi})\sum_{k_1=0}^{\infty}\sum_{k_2=0}^{\ell_1}\cdots\sum_{k_{2m}=0}^{\ell_{2m-1}}\sum_{r=0}^{\ell_{2m}}
    T_2^{k_1+k_2+\cdots+k_{2m}+r}\prod_{j=1}^{2m}Y_j^{\mu_j-\mu_{j+1}}\\
    &=\sum_{\nu,\nu_{2m+1}=0}s_{\nu}(t_{\pi})\sum_{k_1=0}^{\infty}(T_1T_2)^{k_1}\sum_{k_2=0}^{\ell_1}\cdots\sum_{k_{2m}=0}^{\ell_{2m-1}}\sum_{r=0}^{\ell_{2m}}
    \prod_{j=1}^{2m-1}Y_j^{\ell_j}\left(\frac{T_2Y_{j+1}}{Y_j}\right)^{k_{j+1}}Y_{2m}^{\ell_{2m}-r}T_2^r\\
    &=\frac{1}{1-T_1T_2}\sum_{\nu,\nu_{2m+1}=0}s_{\nu}(t_{\pi})\prod_{j=1}^{2m-1}Y_j^{\ell_j}\frac{1-\left(\dfrac{T_2Y_{j+1}}{Y_j}\right)^{\ell_j+1}}{1-\dfrac{T_2Y_{j+1}}{Y_j}}Y_{2m}^{\ell_{2m}}\frac{1-\left(\dfrac{T_2}{Y_{2m}}\right)^{\ell_{2m}+1}}{1-\dfrac{T_2}{Y_{2m}}}\\
    &=\frac{1}{1-T_1T_2}\sum_{\nu,\nu_{2m+1}=0}s_{\nu}(t_{\pi})\prod_{i=1}^{2m-1}
\frac{Y_{i}^{\ell_i+1}-(T_2Y_{i+1})^{\ell_i+1}}{Y_i-T_2Y_{i+1}}\left(\frac{Y_{2m}^{\ell_{2m}+1}-T_2^{\ell_{2m}+1}}{Y_{2m}-T_2}\right).
\end{align*}

\end{proof}

\begin{remark}\label{Rmk}
    For pair $(P_{m+1,m},P_{m,m,1})$, with the same computation, one should replace the multiplicity part of $s_{\nu}(t_{\pi})$ with
    $$\prod_{i=1}^{2m}
\frac{Y_{i}^{\ell_i+1}-(T_2Y_{i-1})^{\ell_i+1}}{Y_i-T_2Y_{i-1}}, 
\qquad
Y_0=1.$$
\end{remark}
{\renewcommand{\thelemma}{4.4}  
\begin{lemma}\label{lemma4.4}
    With the notations above. Then we have
    \begin{align*}
       \sum_{\mu,\mu_n=0}s_{\mu}(t_{\pi})\prod_{j=1}^{2m}Y_j^{\mu_i-\mu_{i+1}}=(1-T_1T_3^m)L(T_1, \pi, Std)L(T_3, \pi, \wedge^2).
    \end{align*}
\end{lemma}}
\begin{proof}
    First, by the Littlewood identity, we have 
$$\prod_{1\le i<j\le 2m+1}\frac{1}{1-\alpha_i\alpha_jT_3}=\sideset{}{'}\sum_{\nu}s_{\nu}(t_\pi)T_3^{\frac{|\nu|}{2}},$$
where the summation $\sideset{}{'}\sum$ goes through all partitions $\nu$ for which each column of the corresponding Young diagram has an even number of boxes. On the other hand, we also have
$$\prod_{i=1}^{2m+1}\frac{1}{1-\alpha_iT_1}=\sum_{k=0}^{\infty}h_k(t_{\pi})T_1^k,$$
where $h_k(x)$ is the complete symmetric polynomial as in Lemma \ref{lemma4.3}. Therefore, by the Pieri's rule, we have 
\begin{align*}
    L(T_1, \pi, Std)L(T_3, \pi, \wedge^2)&=\sideset{}{'}\sum_{\nu}\sum_{k=0}^{\infty}h_k(t_{\pi})s_{\nu}(t_\pi)T_1^kT_3^{\frac{|\nu|}{2}}\\
    &=\sideset{}{'}\sum_{\nu}\sum_{k=0}^{\infty}\left(\sideset{}{''}\sum_{\mu} s_{\mu}(t_\pi)\right)T_1^kT_3^{\frac{|\nu|}{2}}\\
    &=\sum_{\mu} s_{\mu}(t_\pi)\sideset{}{'''}\sum_{\nu}T_1^{|\mu|-|\nu|}T_3^{\frac{|\nu|}{2}},
\end{align*}
where the summation $\sideset{}{''}\sum$ is over all partitions $\mu$ so that $\mu_1\ge\nu_1\ge\mu_2\ge\nu_2\ge\cdots\ge\mu_{2m+1}\ge\nu_{2m+1}$, and the summation $\sideset{}{'''}\sum$ is over all  
partitions $\nu$ so that, for fixed $\mu$, each column of the skew Young diagram of $\mu/\nu$ contains at most one box and hence the partition $\nu$ is determined by $\mu$ uniquely. Thus there is only one term survives in the last summation, which is
$$T_1^{\mu_1-\mu_2+\mu_3-\mu_4+\cdots+\mu_{2m-1}-\mu_{2m}+\mu_{2m+1}}T_3^{\mu_2+\mu_4+\cdots+\mu_{2m}}.$$
Now, by using the notation $Y_{2k+1}$ and $Y_{2k}$ and set $\mu_{2m+2}=0$, we have
$$L(T_1, \pi, Std)L(T_3, \pi, \wedge^2)=\sum_{\mu}s_{\mu}(t_{\pi})\prod_{j=1}^{2m+1}Y_j^{\mu_j-\mu_{j+1}}.$$
Finally, splitting the sum according to whether $\mu_{2m+1}=0$, then we have 
\begin{align*}
    \sum_{\mu}s_{\mu}(t_{\pi})\prod_{j=1}^{2m+1}Y_j^{\mu_j-\mu_{j+1}}&=\sum_{\mu,\mu_{2m+1}=0}s_{\mu}(t_{\pi})\prod_{j=1}^{2m}Y_j^{\mu_j-\mu_{j+1}}+\sum_{\mu,\mu_{2m+1\ge1}}s_{\mu}(t_{\pi})\prod_{j=1}^{2m+1}Y_j^{\mu_j-\mu_{j+1}}\\
    &=\sum_{\mu,\mu_{2m+1}=0}s_{\mu}(t_{\pi})\prod_{j=1}^{2m}Y_j^{\mu_j-\mu_{j+1}}+Y_{2m+1}\sum_{\mu}s_{\mu}(t_{\pi})\prod_{j=1}^{2m+1}Y_j^{\mu_j-\mu_{j+1}}.
\end{align*}
This is 
$$L(T_1, \pi, Std)L(T_3, \pi, \wedge^2)=\sum_{\mu,\mu_{2m+1}=0}s_{\mu}(t_{\pi})\prod_{j=1}^{2m}Y_j^{\mu_j-\mu_{j+1}}+T_1T_3^mL(T_1, \pi, Std)L(T_3, \pi, \wedge^2)$$
and the proof is complete.

\end{proof}
{\renewcommand{\thetheorem}{4.5}
\begin{theorem}
    For all unramified data, the local integral $ I_{loc}(\varphi,w, s_1, s_2)$ is equal to
    \begin{align*}
        \frac{L(m(s_1+s_2)+s_1-mw,\pi,Std)L(m(s_1+s_2)+s_2+mw-m,\pi,Std^{\vee})L(s_1-s_2+w,\pi,\wedge^2)}{\zeta((2m+1)s_1)\zeta((2m+1)s_2)\prod\limits_{i=0}^{m-1}\zeta\!\left((2m+1)w-i\right)\prod\limits_{i=1}^{m}\zeta\!\left((2m+1)(s_1+s_2)-i\right)}.
    \end{align*}
\end{theorem}}
\begin{proof}
Recall that $T_1=q^{mw-m(s_1+s_2)-s_1}$, $T_2=q^{m-mw-m(s_1+s_2)-s_2}$ and $T_3=q^{s_2-s_1-w}$, then one checks that 
\begin{align*}
    \frac{T_2Y_{j+1}}{Y_j}=\begin{cases}
    T_1T_2=X_{j}, & j \mbox{ is even}\\
    T_1^{-1}T_2T_3=X_{j}, & j \mbox{ is odd}
    \end{cases},
\qquad
 \frac{T_2}{Y_{2m}}=T_2T_{3}^{-m}=X_{2m}.
\end{align*}
Now, by Lemma \ref{lemma4.3} and Lemma \ref{lemma4.4}, we have that
\begin{align*}
     \sum_{\nu,\nu_{2m+1}=0}s_{\nu}(t_{\pi})\left(\frac{Y_{2m}^{\ell_{2m}+1}-T_2^{\ell_{2m}+1}}{Y_{2m}-T_2}\right)&\prod_{i=1}^{2m-1}
\frac{Y_{i}^{\ell_i+1}-(T_2Y_{i+1})^{\ell_i+1}}{Y_i-T_2Y_{i+1}}\\
&=(1-T_1T_2)(1-T_1T_3^m)L(T_1, \pi, Std)L(T_2, \pi, Std^{\vee})L(T_3, \pi, \wedge^2)
\end{align*}
Finally, by Proposition \ref{prop4.2}, after multiplying both sides by the zeta factor $Z_m(w,s_1,s_2)$, we are done. 

\end{proof}
{{\renewcommand{\thetheorem}{4.5 B}
\begin{theorem}
    For the pair $(P_{m+1,m},P_{m,m,1})$ and all unramified data, the local integral $ I_{loc}(\varphi,w, s_1, s_2)$ is equal to
    \begin{align*}
        \frac{L(mw-ms_2+s_1,\pi,Std)L(mw+ms_2+(s_1+s_2)-m,\pi,Std)L(s_2-w+2s_1,\pi,\wedge^2)}{\zeta((2m+1)s_1)\zeta((2m+1)(s_1+s_2)-m)\prod\limits_{i=0}^{m-1}\zeta\!\left((2m+1)w-i\right)\prod\limits_{i=0}^{m-1}\zeta\!\left((2m+1)s_2-i\right)}.
    \end{align*}
\end{theorem}}
\begin{proof}
    We let $T_1=q^{ms_2-mw-s_1}$, $T_2=q^{m-ms_2-mw-(s_1+s_2)}$, $T_3=q^{-s_2+w-2s_1}$, and we have
    \begin{align*}
    \frac{T_2Y_{j-1}}{Y_j}=\begin{cases}
    T_2T_1^{-1}=X_{j}, & j \mbox{ is odd}\\
    T_1T_2T_3^{-1}=X_{j}, & j \mbox{ is even}
    \end{cases}.
\end{align*}
    Now, in this case, one can apply Lemma \ref{lemma4.3}, \ref{lemma4.4} and Remark \ref{Rmk} , and Proposition \ref{prop4.2B}.

\end{proof}

\section*{Acknowledgments}
The author is grateful to Dr. Baiying Liu for carefully checking the detailed computations.

\section*{AI Disclosure}
No text in the manuscript is written by AI. Claude was used to search the literature and check computations.

\bibliographystyle{amsalpha}
\bibliography{mybib}

\vspace{5ex}

\noindent Department of Mathematics, Purdue University, West Lafayette, IN 47907, USA.

\noindent E-mail address: {\tt ma1104@purdue.edu}

\end{document}